\documentclass[10pt,letterpaper]{amsart}
\usepackage[margin=1in,headheight=8pt,headsep=13pt]{geometry}
\usepackage[T1]{fontenc}
\usepackage{lmodern}
\usepackage{amsmath,amssymb,mathtools}
\usepackage[hidelinks]{hyperref}
\numberwithin{equation}{section}
\newtheorem{theorem}{Theorem}[section]
\newtheorem{lemma}[theorem]{Lemma}
\newtheorem{proposition}[theorem]{Proposition}
\newtheorem{corollary}[theorem]{Corollary}
\newcommand{\R}{\mathbb R}
\newcommand{\ind}{\mathbf 1}
\newcommand{\dd}{\,d}
\newcommand{\Sch}{\mathcal S}
\newcommand{\weak}{2,\infty}
\title{Endpoint convergence for fractional Schrödinger means}
\author[Jiecheng Chen, Dashan Fan, and Ziyao Liu]{Jiecheng Chen, Dashan Fan, and Ziyao Liu}
\address{Department of Mathematical Science, Zhejiang Normal University,
Jinhua 321004, Zhejiang, China}
\email{jcchen@zjnu.edu.cn}
\address{Department of Mathematical Science, University of Wisconsin--Milwaukee,
Milwaukee 53211, Wisconsin, USA}
\email{fandashan2@zjnu.edu.cn}
\address{General Education College (Department of Military and Physical Education),
Jinhua University of Vocational Technology,
Jinhua 321017, Zhejiang, China}
\email[Corresponding author]{zyliu0604@163.com}
\begin{document}
\begin{abstract}
For $0<\alpha<1$ we prove almost-everywhere convergence of
$e^{it|D|^\alpha}f$ to $f$ at $t=0$ for $f\in H^{\alpha/4}(\R)$,
the endpoint asked about by Dimou and Seeger. A conditional entropy
estimate yields a global weak $L^2$ bound for
$\sup_{|t|<T}|e^{it|D|^\alpha}f-f|$ with the optimal factor $T^{1/4}$.
Sharp symmetric Fourier truncations converge uniformly on compact time
intervals almost everywhere. At the same Sobolev index, the pointwise
error is $o\bigl(|t|^{1/4}(\log(2/|t|))^p\bigr)$ for every $p>1/2$.
\end{abstract}
\maketitle

\section{Introduction}
Fix $0<\alpha<1$. With $\widehat f(\xi)=\int_\R e^{-ix\xi}f(x)\dd x$, set
\[
 U_t f(x)=\frac1{2\pi}\int_\R e^{i(x\xi+t|\xi|^\alpha)}\widehat f(\xi)\dd\xi.
\]
On $L^2$, $U_t=e^{it|D|^\alpha}$ is defined by Plancherel. We write
\[
 \begin{gathered}
 \|f\|_{\dot H^s}=\||D|^s f\|_2,\qquad
 \|f\|_{H^s}=\|(1+|D|^2)^{s/2}f\|_2,\\
 \|v\|_{\weak}=\sup_{\lambda>0}\lambda\,|\{x:|v(x)|>\lambda\}|^{1/2}.
 \end{gathered}
\]
For a measurable set $I$, we write
$\|v\|_{L^{2,\infty}(I)}=\|v\ind_I\|_{\weak}$.
The constants in $\lesssim$ may depend on $\alpha$ and fixed cutoffs.
Other dependencies are indicated explicitly.

For the quadratic phase on $\mathbb R$, Carleson \cite{Carleson} proved
almost-everywhere convergence for $f\in H^{1/4}$; Dahlberg and Kenig
\cite{DahlbergKenig} showed that $s\ge1/4$ is necessary. In the range
$0<\alpha<1$, Walther \cite[Theorem~2.5]{Walther02} proved
\[
 \Big\|\sup_{0<t<1}|U_tf|\Big\|_2\lesssim_{\alpha,s}\|f\|_{H^s},
 \qquad s>\alpha/4,
\]
and the local strong maximal estimate fails below $\alpha/4$
\cite{Walther95}. Almost-everywhere convergence can also fail for
$s<\alpha/4$; see \cite[Theorem~1.4 with $\delta=0$]{WangZhao}.
Dimou and Seeger \cite[\S~1, remark (iv)]{DimouSeeger} asked whether
convergence holds at $s=\alpha/4$. The annular bound in
\cite[Proposition~2.1]{DimouSeeger}, summed by the triangle inequality,
gives \cite[Proposition~2.4]{DimouSeeger}
\[
 \Big\|\sup_{0<t<1}|U_tf|\Big\|_2
 \lesssim_\alpha \|f\|_{B_{2,1}^{\alpha/4}},
 \qquad B_{2,1}^{\alpha/4}(\R)\subsetneq H^{\alpha/4}(\R).
\]
For convergence along prescribed sequences of times, see
\cite{DimouSeeger,SjolinStromberg,ChoKoKohLee}.

For $0\le\gamma<1$, write $s_\gamma=\alpha\max\{1/4,\gamma\}$.
Wang and Zhao \cite[Theorem~1.4]{WangZhao} proved that $s>s_\gamma$
suffices for $U_tf-f=o(t^\gamma)$ a.e.\ as $t\downarrow0$, and that
$s\ge s_\gamma$ is necessary. For $\alpha/4<s<1/2$, Cho and Shiraki
\cite[Theorem~1]{ChoShiraki} proved
\[
 \dim_{\mathrm H}\{x:U_tf(x)\not\to f(x)\text{ as }t\downarrow0\}
 \le \max\left\{1-2s,\ \frac12+\frac{1-4s}{2(1-\alpha)}\right\}
 \qquad(f\in H^s).
\]
At $s=\alpha/4$ we prove Lebesgue nullity of the divergence set, without
a Hausdorff-dimension bound strictly below $1$.

\begin{theorem}\label{thm:max}
Let $s=\alpha/4$. For $T>0$ and $f\in\Sch(\R)$,
\begin{equation}\label{eq:max}
 \Big\|\sup_{0<|t|<T}|U_t f-f|\Big\|_{\weak}
 \le C_\alpha T^{1/4}\|f\|_{\dot H^s}.
\end{equation}
In particular, $\|\sup_{|t|\le1}|U_t f|\|_{\weak}\lesssim_\alpha\|f\|_{H^s}$.
The factor $T^{1/4}$ is \hyperref[proof:time-optimal]{optimal}.
\end{theorem}

\begin{theorem}\label{thm:conv}
Let $f\in H^{\alpha/4}(\R)$. There exists $F:\R\times\R\to\mathbb C$
such that $F(\cdot,t)$ represents $U_tf$ in $L^2(\R)$ for every $t$.
There is a full-measure set $\Omega\subset\R$ such that, for every
$x\in\Omega$, $t\mapsto F(x,t)$ is continuous,
\[
 \lim_{t\to0}F(x,t)=F(x,0)=f(x),
\]
and, for every $T>0$,
\begin{equation}\label{eq:sharp}
 \lim_{A\to\infty}\sup_{|t|\le T}
 \left|\frac1{2\pi}\int_{-A}^A e^{i(x\xi+t|\xi|^\alpha)}\widehat f(\xi)\dd\xi-F(x,t)\right|=0 .
\end{equation}
For every $x\in\Omega$ and every $\vartheta\in C_c^\infty(\R)$ with
$\vartheta(0)=1$, \eqref{eq:sharp} also holds with $U_t\vartheta(D/A)f(x)$
in place of the Fourier integral.
\end{theorem}

\begin{corollary}\label{cor:rate}
Let $f\in H^{\alpha/4}(\R)$, and let $F$ and $\Omega$ be as in
Theorem~\ref{thm:conv}. There is a full-measure subset
$\Omega'\subset\Omega$ on which
\[
 \lim_{t\to0}|t|^{-\gamma}\bigl(F(x,t)-f(x)\bigr)=0
 \qquad(0<\gamma<1/4).
\]
The endpoint hypothesis $f\in H^{\alpha/4}$ is used through the maximal
estimate \eqref{eq:Fdiff}.
\end{corollary}

\begin{corollary}\label{cor:log-rate}
On the same set $\Omega'$ as in Corollary~\ref{cor:rate},
\[
 F(x,t)-f(x)
 =o\!\left(|t|^{1/4}\bigl(\log(2/|t|)\bigr)^p\right)
 \quad(t\to0),\qquad p>1/2 .
\]
\end{corollary}

At $s=\alpha/4$ the two rates follow from \eqref{eq:Fdiff} by
Borel--Cantelli. In particular, the estimate with the sharp maximal factor
$T^{1/4}$ does not settle the almost-everywhere rate $o(|t|^{1/4})$.

In Section~2 we use a single measurable time selector $\tau(x)$ on all
frequency annuli. At frequency $2^j$, partition the line into intervals
$Q$ of length comparable to $2^{(\alpha-1)j}$. For a measurable set $E$
of finite measure, let $e_j(Q)$ denote the local $TT^*$ energy divided by
$|E\cap Q|$, with $e_j(Q)=0$ when $|E\cap Q|=0$.
The summation in Proposition~\ref{prop:local} uses
\[
 \sum_{j,Q:e_j(Q)>\lambda}|E\cap Q|
 \lesssim_\alpha |E|\,\lambda^{-2/3}(1+\log(1/\lambda))^2,
 \qquad 0<\lambda\le1.
\]
Integrating in $\lambda$ bounds the sum of the local energies. Section~\ref{sec:pointwise} treats convergence,
rates and sharpness.

\section{The endpoint maximal estimate}
Fix $\psi\in C_c^\infty(\{1/4<|\xi|<4\})$ equal to one on
$1/2\le|\xi|\le2$. Constants may depend on $\alpha$ and the fixed
cutoffs. Let $j\ge0$, $N=2^j$, and $\tau:\R\to[0,1]$ be measurable. Put
\[
 r_j=N^{\alpha-1},\qquad B_jg(x)=N^{-\alpha/4}U_{\tau(x)}\psi(D/N)g(x).
\]
For $h\in L^1\cap L^2$ and $g\in L^2$, Fubini gives
$\langle B_jg,h\rangle=\langle g,B_j^*h\rangle$, with
\[
 \widehat{B_j^*h}(\xi)
 = N^{-\alpha/4}\overline{\psi(\xi/N)}
   \int_\R e^{-i(x\xi+\tau(x)|\xi|^\alpha)}h(x)\dd x.
\]
By Plancherel,
\begin{align}
 \|B_j^*h\|_2^2
 &=\iint K_j(x-y,\tau(x)-\tau(y))h(y)\overline{h(x)}\dd y\dd x,\label{eq:quad}\\
 K_j(z,v)&=\frac{N^{-\alpha/2}}{2\pi}\int_\R
     e^{i(z\xi+v|\xi|^\alpha)}|\psi(\xi/N)|^2\dd\xi.\notag
\end{align}
At fixed $j$, the absolute integral before forming the kernel is
$O(N^{1-\alpha/2}\|h\|_1^2)$; the $L^2$ extension follows from the
kernel estimate below.

\begin{lemma}\label{lem:kernel}
Let $C_\alpha\ge1$ be a sufficiently large constant depending only on $\alpha$. For $|v|\le1$,
$|K_j(0,v)|\lesssim N^{1-\alpha/2}$ and
$|K_j(z,v)|\lesssim(r_j|z|)^{-1/2}$ for $z\ne0$.
Let $|v|\le\delta$ and $N^{-\alpha}\le\delta\le1$. Then
\begin{equation}\label{eq:majorant}
 |K_j(z,v)|\lesssim H_{j,\delta}(|z|),\qquad
 H_{j,\delta}(\rho)=\frac{(1+\rho/(\delta r_j))^{-2}}{\sqrt{r_j\rho}}
 \quad(\rho>0).
\end{equation}
The majorant decreases and has integral $(\pi/2)\sqrt\delta$ over $(0,\infty)$. For $|z|\ge C_\alpha\delta r_j$ and any integer $L\ge1$,
\begin{equation}\label{eq:far}
 |K_j(z,v)|\lesssim_L N^{1-\alpha/2}(N|z|)^{-L}.
\end{equation}
\end{lemma}

\begin{proof}
Set $\xi=N\eta$, $u=N|z|$, $w=N^\alpha|v|$, and
$\Phi(\eta)=Nz\eta+N^\alpha v|\eta|^\alpha$. Then
\[
 I=\int_\R e^{i\Phi(\eta)}|\psi(\eta)|^2\dd\eta,\qquad
 K_j(z,v)=\frac{N^{1-\alpha/2}}{2\pi}I.
\]
On $1/4\le|\eta|\le4$,
\[
 \begin{aligned}
 \Phi'(\eta)&=Nz+\alpha N^\alpha v\operatorname{sgn}(\eta)
                                |\eta|^{\alpha-1},\
 \Phi''(\eta)&=\alpha(\alpha-1)N^\alpha v|\eta|^{\alpha-2},\\
 |\Phi^{(k)}(\eta)|&\lesssim_{k,\alpha}w\quad(k\ge2).
 \end{aligned}
\]
In particular, $\Phi'$ is monotone on each half-annulus.
For $u\le1$ use $|I|\lesssim1$, also at $z=0$.
If $u>1$ and $w\le c_\alpha u$, choose $c_\alpha$ so that
$|\Phi'|\ge u/2$. The derivatives of $(i\Phi')^{-1}$ then satisfy
$|\partial_\eta^m(i\Phi')^{-1}|\lesssim_{m,\alpha}u^{-1}$.
Integrating by parts $L$ times with
$D^*a=-\partial_\eta(a/(i\Phi'))$ gives
$|I|\le\|(D^*)^L(|\psi|^2)\|_1\lesssim_{L,\alpha,\psi}u^{-L}$,
with no boundary terms. In the remaining case $u>1$ and
$w>c_\alpha u$, $|\Phi''|\gtrsim_\alpha w$ on each half-annulus.
The second-derivative van der Corput estimate gives
$|I|\lesssim_\alpha w^{-1/2}\lesssim_\alpha u^{-1/2}$. Hence
\[
 |K_j(z,v)|\lesssim
 N^{1-\alpha/2}(N|z|)^{-1/2}
 =N^{(1-\alpha)/2}|z|^{-1/2}=(r_j|z|)^{-1/2}.
\]

Set $D_0=\delta N^\alpha\ge1$, so $w\le D_0$. For
$u\ge C_\alpha D_0$ one has $w\le c_\alpha u$, and the
integration-by-parts bound gives \eqref{eq:far}. Taking $L=3$
there, we have
\[
 u^{-3}(1+u/D_0)^2\le4u^{-1}\le4u^{-1/2}\qquad(u\ge1).
\]
For $u\le C_\alpha D_0$, the factor $(1+u/D_0)^{-2}$ is bounded
below. This proves \eqref{eq:majorant}. For $x>0$,
\[
 \frac{H'_{j,\delta}(x)}{H_{j,\delta}(x)}
 =-\frac1{2x}-\frac2{\delta r_j+x}<0 .
\]
Finally,
\[
 \int_0^\infty H_{j,\delta}(u)\dd u
 =\sqrt\delta\int_0^\infty y^{-1/2}(1+y)^{-2}\dd y
 =\frac\pi2\sqrt\delta .
\]
\end{proof}

The diagonal $x=y$ is null in \eqref{eq:quad}. Set
$W_j(z)=H_{j,1}(|z|)$ for $z\ne0$ and $W_j(0)=0$. Then
$\|W_j\|_1=\pi$. By \eqref{eq:quad}, \eqref{eq:majorant} and Young's
inequality,
\[
 \|B_j^*h\|_2^2
 \lesssim \big\|W_j*|h|\big\|_2\|h\|_2
 \le \|W_j\|_1\|h\|_2^2=\pi\|h\|_2^2.
\]
Thus $B_j^*$ extends to $L^2$ and is the Hilbert-space adjoint of
the bounded realization of $B_j$ on $L^2$.

Let $|h|\le\ind_E$, $0<|E|<\infty$, and $\mu(S)=|S\cap E|$. Write $\mathcal D_\ell$ for the half-open dyadic intervals of length $2^{-\ell}$. For $m_j=\lfloor(1-\alpha)j\rfloor$ and $Q\in\mathcal D_{m_j}$,
\[
 r_j\le|Q|<2r_j,\qquad e_j(Q)=\mu(Q)^{-1}\|B_j^*(h\ind_Q)\|_2^2 .
\]
Put $e_j(Q)=0$ if $\mu(Q)=0$ and omit zero-mass cells from all ratios. For $S\subset E\cap Q$,
\[
 \sup_x\int_S|x-y|^{-1/2}\dd y
 \le\int_0^\infty\min(|S|,2u^{-2})\dd u=2\sqrt{2|S|}.
\]
Thus \eqref{eq:quad} and Lemma~\ref{lem:kernel} give
\begin{equation}\label{eq:small}
 \|B_j^*(h\ind_S)\|_2^2
 \lesssim r_j^{-1/2}|S|^{3/2}
 \lesssim \mu(Q)\bigl(|S|/\mu(Q)\bigr)^{3/2}.
\end{equation}
In particular, $e_j(Q)\lesssim1$.

Fix $d,k\ge1$. Let $\{J_b\}$ be the half-open partition of $[0,1]$
into $2^d$ intervals of length $\delta=2^{-d}$, with the last interval
also containing $1$. Let $P$ range over the $k$th dyadic generation in
$Q$. Set
\[
 \begin{gathered}
 p_{P,b}=\frac{\mu(P\cap\tau^{-1}(J_b))}{\mu(P)},\qquad
 q_b=\frac{\mu(Q\cap\tau^{-1}(J_b))}{\mu(Q)},\\
 I_{j,k,d}(Q)=\sum_P\frac{\mu(P)}{\mu(Q)}
       \sum_{b:q_b>0}p_{P,b}\log\frac{p_{P,b}}{q_b}.
 \end{gathered}
\]
Use $0\log0=0$. If $q_b=0$, then $p_{P,b}=0$ for every positive-mass $P$.

\begin{lemma}\label{lem:local}
For $d\le\alpha j$,
\begin{equation}\label{eq:energy}
 e_j(Q)\lesssim 2^{-d/2}+2^{d-k/2}+I_{j,k,d}(Q)^{3/2}.
\end{equation}
The constant is independent of $j,d,k,Q,E,h,\tau$.
\end{lemma}
\begin{proof}
Write $I=I_{j,k,d}(Q)$ and $\Phi(u)=u\log u-u+1$. Since
$\sum_P\mu(P)p_{P,b}=\mu(Q)q_b$,
\[
 \mu(Q) I=\sum_{P,b:q_b>0}\mu(P)q_b\Phi(p_{P,b}/q_b).
\]
Let $S$ be the union of $E\cap P\cap\tau^{-1}(J_b)$ over
$p_{P,b}>2q_b$. Since $\Phi\ge0$ and $\Phi(u)/u=\log u-1+u^{-1}$
is increasing for $u\ge1$,
\[
 \begin{aligned}
 (\log2-1/2)|S|&\le\mu(Q)I,\\
 \|B_j^*(h\ind_S)\|_2^2&\lesssim\mu(Q)I^{3/2}
 \end{aligned}
\]
by \eqref{eq:small}.

Enumerate the $k$th-generation subintervals of $Q$ as $P_n$ in
spatial order and put $L=|P_n|=2^{-k}|Q|$. For $G=(E\cap Q)\setminus S$,
set $g_b=h\ind_{G\cap\tau^{-1}(J_b)}$, $a_{n,b}=\int_{P_n}|g_b|$,
and $A_b=\sum_n a_{n,b}$. Then
\[
 a_{n,b}\le 2\mu(P_n)q_b\le2Lq_b,\qquad \sum_b A_b\le\mu(Q).
\]
For the pairs $|n-n'|\le1$, use $|g_b|\le1$ and $|x-y|\le2L$:
\[
 \begin{aligned}
 \sum_{|n-n'|\le1}
 \int_{P_n}\int_{P_{n'}}
 \frac{|g_b(x)g_b(y)|}{\sqrt{r_j|x-y|}}\dd y\,\dd x
 &\le A_b\int_{|z|\le2L}(r_j|z|)^{-1/2}\dd z\\
 &\lesssim A_b(L/r_j)^{1/2}.
 \end{aligned}
\]
If $|n-n'|\ge2$, the distance is at least $(|n-n'|-1)L$ and the time difference is at most $\delta$. By \eqref{eq:majorant} and monotonicity,
\[
 \begin{aligned}
 \sum_{|n-n'|\ge2} H_{j,\delta}((|n-n'|-1)L)a_{n',b}
 &\le 4q_bL\sum_{m\ge1}H_{j,\delta}(mL)\\
 &\le 4q_b\int_0^\infty H_{j,\delta}(u)\dd u
 \lesssim q_b\sqrt\delta .
 \end{aligned}
\]
Multiplying by $a_{n,b}$ and summing in $n$ therefore gives
$\|B_j^*g_b\|_2^2\lesssim ((L/r_j)^{1/2}+q_b\sqrt\delta)A_b$.
Since there are $\delta^{-1}$ time bins and $\sum_b q_b=1$,
Cauchy--Schwarz gives
\[
 \begin{aligned}
 (\textstyle\sum_b\sqrt{A_b})^2
 &\le\delta^{-1}\textstyle\sum_b A_b\le\delta^{-1}\mu(Q),\
 (\textstyle\sum_b\sqrt{q_b A_b})^2
 &\le (\textstyle\sum_b q_b)(\textstyle\sum_b A_b)\\
  &=\textstyle\sum_b A_b\le\mu(Q).
 \end{aligned}
\]
Hence
\[
 \|B_j^*(h\ind_G)\|_2
 \lesssim\sqrt{\mu(Q)}\bigl((L/r_j)^{1/4}\delta^{-1/2}+\delta^{1/4}\bigr).
\]
Adding the estimate for $S$ and squaring gives
\[
 \begin{aligned}
 e_j(Q)&\lesssim (L/r_j)^{1/2}\delta^{-1}+\delta^{1/2}+I^{3/2}\\
       &\lesssim 2^{d-k/2}+2^{-d/2}+I^{3/2}.
 \end{aligned}
\]
Here $L/r_j<2^{1-k}$ and $\delta=2^{-d}$.
\end{proof}

\begin{lemma}\label{lem:entropy}
For $d,k\ge1$,
\begin{equation}\label{eq:entropy}
 \sum_{j\ge0}\sum_{Q\in\mathcal D_{m_j}}\mu(Q)I_{j,k,d}(Q)
 \le\left(1+\frac{k}{1-\alpha}\right)d(\log2)|E|.
\end{equation}
\end{lemma}
\begin{proof}
For $R\in\mathcal D_\ell$ with $\mu(R)>0$, put
$p_{R,b}=\mu(R\cap\tau^{-1}(J_b))/\mu(R)$. Omit the
zero-mass intervals and set
\[
 H_\ell=-\frac1{|E|}
  \sum_{\substack{R\in\mathcal D_\ell\\\mu(R)>0}}\mu(R)\sum_b p_{R,b}\log p_{R,b}.
\]
Concavity of entropy gives $0\le H_{\ell+1}\le H_\ell\le d\log2$. Expanding the logarithm in $I_{j,k,d}$ and summing first in each parent's descendants gives
\[
 \sum_{Q\in\mathcal D_{m_j}}\mu(Q)I_{j,k,d}(Q)=|E|(H_{m_j}-H_{m_j+k}).
\]
An increment $H_\ell-H_{\ell+1}$ appears only when
\[
 \ell-k+1\le m_j\le\ell
 \quad\Longleftrightarrow\quad
 \frac{\ell-k+1}{1-\alpha}\le j<\frac{\ell+1}{1-\alpha}.
\]
Thus it appears at most $1+k/(1-\alpha)$ times. Sum the nonnegative increments.
\end{proof}

\begin{proposition}\label{prop:local}
Let $|E|<\infty$, $|h|\le\ind_E$, and let $\tau:\R\to[0,1]$ be measurable. Then
\begin{equation}\label{eq:localsum}
 \sum_{j\ge0}\sum_{Q\in\mathcal D_{m_j}}\|B_j^*(h\ind_Q)\|_2^2
 \lesssim_\alpha |E|.
\end{equation}
\end{proposition}
\begin{proof}
For $0<\lambda\le1$ take
\[
 d=\left\lceil2\log_2(C/\lambda)\right\rceil,\hspace{1em}
 k=\left\lceil2d+2\log_2(C/\lambda)\right\rceil.
\]
If $C_0$ is the constant in \eqref{eq:energy}, take $C\ge\max(2,4C_0)$.
Then
\[
 C_0(2^{-d/2}+2^{d-k/2})\le 2C_0\lambda/C\le\lambda/2.
\]
For $j\ge d/\alpha$, $e_j(Q)>\lambda$ implies
$I_{j,k,d}(Q)>(\lambda/(2C_0))^{2/3}$. For $j<d/\alpha$ the mass
at each scale is $|E|$. By \eqref{eq:entropy}, using the same $d,k$ at
every scale,
\[
 \sum_{j,Q:e_j(Q)>\lambda}\mu(Q)
 \lesssim_\alpha |E|\bigl(1+d/\alpha+\lambda^{-2/3}(1+k)d\bigr)
 \lesssim_\alpha |E|\lambda^{-2/3}(1+\log(1/\lambda))^2.
\]
The bound is integrable, since
\[
 \int_0^1\lambda^{-2/3}(1+\log(1/\lambda))^2\dd\lambda
 =\int_0^\infty e^{-u/3}(1+u)^2\dd u<\infty .
\] By \eqref{eq:small}, $0\le e_j(Q)\le C_*$ for a fixed
$C_*\ge1$. For $1<\lambda\le C_*$ the superlevel sum is bounded
by its value at $1$, and for $\lambda>C_*$ it vanishes.
Since $e_j(Q)=\int_0^\infty\ind_{\{e_j(Q)>\lambda\}}\dd\lambda$,
Tonelli gives
\[
 \begin{aligned}
 \sum_{j\ge0}\sum_{Q\in\mathcal D_{m_j}}\mu(Q)e_j(Q)
 &=\int_0^\infty
  \sum_{j\ge0}\ \sum_{\substack{Q\in\mathcal D_{m_j}\\e_j(Q)>\lambda}}
      \mu(Q)\dd\lambda\\
 &\lesssim_\alpha |E|.
 \end{aligned}
\]
\end{proof}

Let $|E|<\infty$ and $|h|\le\ind_E$. Enumerate $\mathcal D_{m_j}$
as $(Q_n)_{n\in\mathbb Z}$ in spatial order and put
$h_n=h\ind_{Q_n}$, $u_n=B_j^*h_n$. Choose an integer $L_0>C_\alpha+1$, with
$C_\alpha$ as in \eqref{eq:far}. For any finite set of cell indices,
each $n$ has at most $2L_0+1$ neighbors and
\[
 \sum_{|n-n'|\le L_0}|\langle u_n,u_{n'}\rangle|
 \le \tfrac12\sum_{|n-n'|\le L_0}(\|u_n\|_2^2+\|u_{n'}\|_2^2)
 \le(2L_0+1)\sum_n\|u_n\|_2^2 .
\]
For the other pairs,
$|x-y|\ge(|n-n'|-1)|Q_n|\ge L_0 r_j>C_\alpha r_j$.
By \eqref{eq:far} with $\delta=1$ and $L=2$, the kernel is bounded by
\[
 V_j(z)=C_\alpha N^{-1-\alpha/2}|z|^{-2}\ind_{\{|z|\ge C_\alpha r_j\}},
 \qquad \|V_j\|_1\lesssim N^{-3\alpha/2}.
\]
For any finite set of cell indices, the sum over its far pairs is
bounded by
\[
 \begin{aligned}
 \sum_{|n-n'|>L_0}|\langle u_{n'},u_n\rangle|
 &\le\sum_{|n-n'|>L_0}\int_{Q_n}\int_{Q_{n'}}
      V_j(x-y)|h(y)h(x)|\dd y\,\dd x\\
 &\le \langle V_j*|h|,|h|\rangle
 \le \|V_j\|_1\|h\|_2^2 .
 \end{aligned}
\]
Since $\sum_{|n|\le m}h_n\to h$ in $L^2$ by disjointness,
$\sum_{|n|\le m}u_n\to B_j^*h$ in $L^2$. Letting $m\to\infty$ gives
\[
 \|B_j^*h\|_2^2
 \lesssim\sum_n\|u_n\|_2^2+2^{-3\alpha j/2}\|h\|_2^2 .
\]
Summing in $j$ and using Proposition~\ref{prop:local}, specifically
\eqref{eq:localsum}, gives
\[
 \sum_{j\ge0}\|B_j^*h\|_2^2\lesssim_\alpha |E| \qquad (|h|\le\ind_E).
\]
Thus for $v=\sum_j B_jg_j$, a finite sum,
\[
 |\langle v,h\rangle|\lesssim_\alpha |E|^{1/2}
     \Big(\sum_j\|g_j\|_2^2\Big)^{1/2}.
\]
Take $E=\{|v|>\lambda\}\cap[-R,R]$ and $h=v/|v|$ on $E$, zero
elsewhere. Then $\lambda|E|\le|\langle v,h\rangle|$.
Letting $R\to\infty$, we get
\begin{equation}\label{eq:weakfinite}
 \Big\|\sum_j B_jg_j\Big\|_{\weak}
 \lesssim_\alpha\Big(\sum_j\|g_j\|_2^2\Big)^{1/2}.
\end{equation}

\begin{proof}[Proof of Theorem~\ref{thm:max}]
Choose $\chi\in C_c^\infty(\R)$ with $0\le\chi\le1$, $\chi=1$
on $[-1,1]$, and $\chi=0$ for $|\xi|\ge2$. Set
\[
 f_0=\chi(D)f,\qquad f_1=(1-\chi(D))f,\qquad
 \Delta_j=\chi(2^{-j}D)-\chi(2^{1-j}D)\quad(j\ge0).
\]
For $g_j=2^{js}\Delta_j f_1$, $B_jg_j=U_{\tau(x)}\Delta_jf_1$ and
$\sum_j\|g_j\|_2^2\lesssim \|f_1\|_{\dot H^s}^2$. Since $\chi(2D)f_1=0$,
\[
 \sum_{j=0}^J B_jg_j=U_{\tau(x)}\chi(2^{-J}D)f_1
 \longrightarrow U_{\tau(x)}f_1
\]
uniformly in $x$ and $\tau$ by dominated convergence in Fourier
space. First pass to the limit in \eqref{eq:weakfinite} for each
selector. On finite time grids choose the first maximizer, then use
increasing grids and time continuity to obtain
\[
 \Big\|\sup_{0\le t\le1}|U_tf_1|\Big\|_{\weak}\lesssim_\alpha\|f_1\|_{\dot H^s}.
\]
For the low-frequency term, $\operatorname{supp}\widehat f_0\subset[-2,2]$ and
$|\xi|^\alpha\le2^{\alpha-s}|\xi|^s$ there. By Plancherel and
$U_tf_0-f_0=i\int_0^t U_u|D|^\alpha f_0\dd u$,
\[
 \Big\|\sup_{0\le t\le1}|U_tf_0-f_0|\Big\|_2
 \le\int_0^1 \|U_u|D|^\alpha f_0\|_2\dd u
 \lesssim\|f\|_{\dot H^s}.
\]
The weak $L^2$ quasi-triangle inequality and $\|f_1\|_2\le\|f_1\|_{\dot H^s}$
give
\[
 \begin{aligned}
 \Big\|\sup_{0<t<1}|U_tf-f|\Big\|_{\weak}
 &\lesssim \Big\|\sup_{0<t<1}|U_tf_0-f_0|\Big\|_2
        +\Big\|\sup_{0<t<1}|U_tf_1|\Big\|_{\weak}+\|f_1\|_2\\
 &\lesssim_\alpha\|f\|_{\dot H^s}.
 \end{aligned}
\]

For $R=T^{1/\alpha}$ and $f_R=f(R\,\cdot)$,
\[
 \begin{gathered}
 U_t f_R(x)=U_{R^\alpha t}f(Rx),\\
 \|f_R\|_{\dot H^s}=R^{s-1/2}\|f\|_{\dot H^s},\qquad
 \|v(R\,\cdot)\|_{\weak}=R^{-1/2}\|v\|_{\weak}.
 \end{gathered}
\]
The positive-time bound at $T=1$ applied to $f_R$ therefore gives
\[
 \Big\|\sup_{0<t<T}|U_t f-f|\Big\|_{\weak}
 \lesssim_\alpha R^{1/2}\|f_R\|_{\dot H^s}
 =T^{1/4}\|f\|_{\dot H^s}.
\]
For complex $f$, evenness of $|\xi|^\alpha$ gives
\[
 U_{-t}f=\overline{U_t(\overline f)},\qquad
 |U_{-t}f-f|=|U_t(\overline f)-\overline f|.
\]
Apply the positive-time bound to $\overline f$, which has the same
$\dot H^s$ norm, and combine the two suprema to get \eqref{eq:max}.
For $T=1$, adding $|f|$ in weak $L^2$ gives the bound without the
difference.
\end{proof}

\section{Pointwise convergence and sharpness}\label{sec:pointwise}
We first prove Theorem~\ref{thm:conv}. Fix $s=\alpha/4$ and take
$f_n\in\Sch$ with $\|f_n-f\|_{H^s}\le2^{-2n}$.
For each integer $M\ge1$, \eqref{eq:max} and the bound on
$\|f_{n+1}-f_n\|_{H^s}$ give
\[
 \left|\left\{x:\sup_{|t|\le M}|U_t(f_{n+1}-f_n)(x)|>2^{-n}\right\}\right|
 \lesssim_{\alpha,M}2^{-2n}.
\]
By Borel--Cantelli, there is a full-measure set $\Omega_M$ on which $U_tf_n(x)$ converges uniformly for $|t|\le M$. On $\Omega_0=\bigcap_{M\ge1}\Omega_M$ the limits agree on overlapping intervals. Denote their common value by $F(x,t)$ and set $F=0$ off $\Omega_0$.
This defines a jointly measurable function. For each fixed $t$, $U_tf_n\to U_tf$ in $L^2$, so uniqueness of the limit in measure on bounded intervals gives
$F(\cdot,t)=U_tf$ almost everywhere. Removing one more null set ensures $F(x,0)=f(x)$ on $\Omega_0$. Applying Fatou to the same approximants yields
\begin{align}
 \Big\|\sup_{|t|\le M}|F(\cdot,t)|\Big\|_{\weak}
 &\lesssim_{\alpha,M}\|f\|_{H^s},\label{eq:Fmax}\\
 \Big\|\sup_{0<|t|<T}|F(\cdot,t)-F(\cdot,0)|\Big\|_{\weak}
 &\le C_\alpha T^{1/4}\|f\|_{\dot H^s}\qquad(T>0).\label{eq:Fdiff}
\end{align}

Fix $M\in\mathbb N$, $M\ge1$, and put $X=C([-M,M])$ and
$F_M(x)=F(x,\cdot)|_{[-M,M]}$. The space $X$ is separable. The maps
$x\mapsto(t\mapsto U_tf_n(x))$ are continuous as maps into $X$ by
dominated convergence in Fourier space;
their limit on the measurable set $\Omega_0$ gives strong measurability.
By \eqref{eq:Fmax},
\[
 \int_S\|F_M(x)\|_X\dd x\le 2|S|^{1/2}\big\|\,\|F_M\|_X\,\big\|_{\weak}
 \qquad (|S|<\infty).
\]
In particular $F_M\in L^1_{\mathrm{loc}}(\R;X)$. Banach-valued Lebesgue differentiation gives a full-measure set $\Lambda_M$ satisfying
\begin{equation}\label{eq:leb}
 \int_{|z|<r}\|F_M(x-z)-F_M(x)\|_X\dd z=o(r)\qquad(r\downarrow0).
\end{equation}
This form of differentiation follows by approximation in local $L^1(\R;X)$ by continuous functions and the scalar Hardy--Littlewood maximal theorem applied to the norm of the difference.

For $\vartheta\in C_c^\infty(\R)$ with $\vartheta(0)=1$, set $\kappa=\mathcal F^{-1}\vartheta$ and $\kappa_A(z)=A\kappa(Az)$. The bound on $\int_S\|F_M\|_X$ and Schwartz decay give absolute
Bochner integrability for every $x$. For any fixed $t\in[-M,M]$,
evaluation at $t$ commutes with this integral. Since
$F(\cdot,t)=U_tf$ in $L^2$ and $\kappa_A\in L^2$, convolution is
independent of the spatial representative at every $x$. Fourier inversion
then gives, for every $(x,t)\in\R\times[-M,M]$,
\[
 [(\kappa_A*F_M)(x)](t)=\kappa_A*U_tf(x)=U_t\vartheta(D/A)f(x).
\]

For $x\in\Lambda_M$ put
\[
 G_x(z)=\|F_M(x-z)-F_M(x)\|_X,\qquad
 A_x(r)=\frac1r\int_{|z|<r}G_x(z)\dd z.
\]
By \eqref{eq:leb}, $A_x(r)\to0$ as $r\downarrow0$. The weak $L^2$
bound also gives
\[
 A_x(r)\lesssim r^{-1/2}\big\|\,\|F_M\|_X\,\big\|_{\weak}
                  +\|F_M(x)\|_X.
\]
Put $B_x=\sup_{r>0}A_x(r)<\infty$. For $A\delta>1$, the bound
$|\kappa_A(z)|\lesssim_\vartheta A(1+A|z|)^{-2}$ gives
\[
 \begin{aligned}
 \|(\kappa_A*F_M)(x)-F_M(x)\|_X
 &\le\int_\R |\kappa_A(z)|G_x(z)\dd z\\
 &\lesssim_\vartheta\sum_{n\ge0}2^{-n}A_x(2^n/A)\\
 &\lesssim_\vartheta\sup_{0<r\le\delta}A_x(r)
                +\frac{B_x}{A\delta}.
 \end{aligned}
\]
In the series the first term is for $|z|<A^{-1}$, and the others
are for $2^{n-1}/A\le |z|<2^n/A$. Split at $2^n/A=\delta$ and
sum the geometric tail. Let $A\to\infty$ and then $\delta\downarrow0$.
For every $x$ in
\[
 \Omega_{\rm sm}=\Omega_0\cap\bigcap_{M\ge1}\Lambda_M,
\]
every $\vartheta$, and every $T>0$, take an integer $M\ge T$ to obtain
\[
 \sup_{|t|\le T}|U_t\vartheta(D/A)f(x)-F(x,t)|
 \le \|(\kappa_A*F_M)(x)-F_M(x)\|_{C([-M,M])}\longrightarrow0.
\]
The set $\Omega_{\rm sm}$ is independent of the cutoff and of $T$.

We next treat the sharp symmetric cutoff separately.

\begin{lemma}\label{lem:sharp}
Let $I\subset\R$ be a bounded interval, $M>0$, and $N=2^j\ge1$. If $\widehat g$ is supported in $N/2\le|\xi|\le2N$, then
\[
 \Big\|\sup_{\substack{|t|\le M\\ A\ge0}}
        |U_t\ind_{[-A,A]}(D)g|\Big\|_{L^2(I)}
 \lesssim_{\alpha,I,M}N^{\alpha/4}\|g\|_2.
\]
\end{lemma}
\begin{proof}
For measurable $\tau:I\to[-M,M]$ and $a:I\to[0,\infty)$ consider
\[
 L_{\tau,a}g(x)=\frac{N^{-\alpha/4}}{2\pi}\int_{|\xi|\le a(x)}
    e^{i(x\xi+\tau(x)|\xi|^\alpha)}\psi(\xi/N)\widehat g(\xi)\dd\xi,
    \qquad x\in I.
\]
The compact Fourier support and $|I|<\infty$ give boundedness for
fixed $N$ by Cauchy--Schwarz. Plancherel and Fubini give the kernel
$K_{j,B}(x-y,\tau(x)-\tau(y))$ of $L_{\tau,a}L_{\tau,a}^*$, where
$B=\min(a(x),a(y))$ and
\[
 K_{j,B}(z,v)=\frac{N^{-\alpha/2}}{2\pi}\int_{|\xi|\le B}
      e^{i(z\xi+v|\xi|^\alpha)}|\psi(\xi/N)|^2\dd\xi .
\]
Uniformly for $B\ge0$, $|v|\le2M$, $z\ne0$, and $b=C_\alpha(1+2M)$,
\begin{equation}\label{eq:sharpker}
 |K_{j,B}(z,v)|\lesssim_\alpha
 \begin{cases}
   (r_j|z|)^{-1/2}, & 0<|z|<br_j,\\
   N^{-\alpha/2}|z|^{-1}, & |z|\ge br_j.
 \end{cases}
\end{equation}
Indeed, rescale to $\xi=N\eta$. Write $a_B(\eta)=|\psi(\eta)|^2\ind_{[-B/N,B/N]}(\eta)$.
On either half-annulus $J$, the indicator has at most one jump,
so
\[
 \|a_B\|_{L^\infty(J)}+\operatorname{Var}_J(a_B)
 \le 2\||\psi|^2\|_\infty+\int_J\big|(|\psi|^2)'(\eta)\big|\dd\eta .
\]
Integration by parts against the variation measure reduces the
oscillatory integral with amplitude $a_B$ to the phase-only
bound on subintervals of $J$, with this uniform factor.
With $u=N|z|$ and $w=N^\alpha|v|$, the unnormalized integral is
$O(1)$ for $u\le1$. For $u>1$, the derivatives in
Lemma~\ref{lem:kernel} give
\[
 \begin{aligned}
 w\le c_\alpha u: &\quad |\Phi'|\ge u/2,\
       \quad \Phi'\text{ monotone},\\
 &\quad \left|\int_J e^{i\Phi}a_B\right|\lesssim u^{-1},\\
 w>c_\alpha u: &\quad |\Phi''|\gtrsim_\alpha w,\\
 &\quad \left|\int_J e^{i\Phi}a_B\right|\lesssim w^{-1/2}.
 \end{aligned}
\]
Both estimates imply $O(u^{-1/2})$. Choose $C_\alpha>1$
in $b$ so that $|z|\ge br_j$ implies $u>1$ and
$w\le2MN^\alpha\le c_\alpha u$. In this region
$N^{1-\alpha/2}u^{-1}=N^{-\alpha/2}|z|^{-1}$,
giving the second line of \eqref{eq:sharpker}.

Let $D_I=|I|>0$ and choose $C_\alpha$ in $b$ so that $b\ge1$.
The two parts of the Schur integral over positive $z$ satisfy
\[
 \begin{aligned}
 \int_0^{\min(D_I,br_j)}\frac{\dd z}{\sqrt{r_j z}}
 &=2\sqrt{\frac{\min(D_I,br_j)}{r_j}}
 \le 2\sqrt b\lesssim_\alpha (1+M)^{1/2},\\
 \int_{\min(D_I,br_j)}^{D_I}\frac{N^{-\alpha/2}}{z}\,\dd z
 &= N^{-\alpha/2}\log_+\!\frac{D_I}{br_j}\\
 &\le \log_+\!\frac{D_I}{b}
      +(1-\alpha)N^{-\alpha/2}\log N
 \le \log_+ D_I+\frac{2(1-\alpha)}{e\alpha}.
 \end{aligned}
\]
Here $r_j=N^{\alpha-1}$ and $\log_+u=\max(0,\log u)$.
The same even majorant
bounds the row and column integrals since $|x-y|\le D_I$ on
$I\times I$. Hence Schur's test gives
\[
 \|L_{\tau,a}\|_{L^2(\R)\to L^2(I)}^2
 =\|L_{\tau,a}L_{\tau,a}^*\|_{L^2(I)\to L^2(I)}
 \lesssim_\alpha (1+M)^{1/2}+1+\log_+D_I,
\]
uniformly in $N$ and both selectors.

For fixed $x$, dominated convergence with the $L^1$ Fourier
amplitude gives joint continuity in $(t,A)$: if $(t_n,A_n)\to(t,A)$,
the integrands converge away from $\xi=\pm A$. It suffices to
take $(t,A)\in[-M,M]\times[0,2N]$. On a finite subset of a
countable dense grid take the first maximizing pair at each $x$;
these are measurable selectors. The Schur bound is independent
of the grid and of the selected cutoff. Monotone convergence
for the squares of these maxima and continuity give the
bound for the full supremum. Undoing $N^{-\alpha/4}$ proves the lemma.
\end{proof}

Use $f_0,f_1,\Delta_j$ from the proof of Theorem~\ref{thm:max} and set
\[
 m_{j,M}(x)=\sup_{\substack{|t|\le M\\ A\ge0}}|U_t\ind_{[-A,A]}(D)\Delta_j f_1(x)|.
\]
By Lemma~\ref{lem:sharp} and Plancherel,
\[
 \int_I\sum_{j\ge0}m_{j,M}(x)^2\dd x
 \lesssim_{\alpha,I,M}\sum_{j\ge0}2^{j\alpha/2}\|\Delta_jf_1\|_2^2
 \lesssim_{\alpha,I,M}\|f\|_{H^s}^2.
\]
By Tonelli the set
\[
 \Omega_{\rm sh}=\bigcap_{M\in\mathbb N,\ M\ge1}
   \bigl\{x:\textstyle\sum_{j\ge0}m_{j,M}(x)^2<\infty\bigr\}
\]
has full measure (take $I=[-n,n]$ for every $n\ge1$). Fix
$x\in\Omega_{\rm sm}\cap\Omega_{\rm sh}$. For $2^J\le A<2^{J+1}$,
$J\ge2$, the cutoff is one on the supports of $f_0$ and $\Delta_j f_1$ for
$j\le J-1$ and vanishes on those for $j\ge J+2$, up to endpoints.
Telescoping gives
\[
 U_t\ind_{[-A,A]}(D)f=U_t\chi(2^{-(J-1)}D)f+
                   \sum_{j=J}^{J+1}U_t\ind_{[-A,A]}(D)\Delta_jf_1 .
\]
The first term converges uniformly for $|t|\le M$ by the smooth
result; the last two terms are bounded by $m_{J,M}(x)+m_{J+1,M}(x)$,
which tends to zero. Thus $\Omega=\Omega_{\rm sm}\cap\Omega_{\rm sh}$
works in Theorem~\ref{thm:conv}.

\begin{proof}[Proof of Corollaries~\ref{cor:rate} and~\ref{cor:log-rate}]
Put $M_n(x)=\sup_{0<|t|\le2^{-n}}|F(x,t)-F(x,0)|$. By
continuity and \eqref{eq:Fdiff}, for $p>1/2$ and $\varepsilon>0$,
\[
 \sum_{n\ge1}\big|\{M_n>\varepsilon 2^{-n/4}n^p\}\big|
 \lesssim_\alpha \varepsilon^{-2}\|f\|_{\dot H^s}^2
           \sum_{n\ge1} n^{-2p}<\infty .
\]
Borel--Cantelli for $\varepsilon=1/m$, $m\in\mathbb N$,
gives $M_n=o(2^{-n/4}n^p)$ almost everywhere. For
$2^{-n-1}<|t|\le2^{-n}$, we have
$2^{-n/4}n^p\asymp_p |t|^{1/4}(\log(2/|t|))^p$.
Intersect the full-measure sets for $p\downarrow1/2$ along a
sequence and with $\Omega$. This gives the logarithmic rate
for all $p>1/2$ on a common set $\Omega'$. Since
$|t|^{1/4-\gamma}(\log(2/|t|))^p\to0$ for $\gamma<1/4$,
the power rates hold there as well.
\end{proof}

\begin{proposition}\label{prop:sharp}
If $s<\alpha/4$, each maximal operator
\[
 f\longmapsto \sup_{0<t<1}|U_tf|,\qquad
 f\longmapsto \sup_{0<t<1}|U_tf-f|
\]
is unbounded from $H^s(\R)$ to $L^{2,\infty}([-1,1])$ on Schwartz data.
\end{proposition}
\begin{proof}
Fix a nonzero nonnegative $\varphi\in C_c^\infty((-1,1))$. For large $N$, put
\[
 W=cN^{1-\alpha/2},\qquad v_N=\alpha N^{\alpha-1},\qquad
 \widehat g_N(\xi)=W^{-1/2}\varphi((\xi-N)/W).
\]
Then $\|g_N\|_{H^s}\asymp N^s$. For $x\in I_N=[-v_N/2,-v_N/4]$ put $t_x=-x/v_N\in[1/4,1/2]$.
For $\xi=N+Wu$, the coefficient of $Wu$ in the phase is
$x+t_x v_N=0$. The remainder after the constant term has absolute
value at most $C_\alpha N^{\alpha-2}W^2=C_\alpha c^2$ on $|u|\le1$.
Take $c>0$ with $C_\alpha c^2\le\pi/4$. Taking the real part after
demodulation gives $|U_{t_x}g_N(x)|\gtrsim W^{1/2}$. On the other hand
\[
 |g_N(x)|\lesssim_L W^{1/2}(1+W|x|)^{-L},
 \qquad W|x|\gtrsim_\alpha cN^{\alpha/2}\quad(x\in I_N).
\]
Let $\mathcal M$ be either maximal operator in the statement.
For large $N$, $I_N\subset[-1,1]$ and
\[
 \|\mathcal M g_N\|_{L^{2,\infty}([-1,1])}
 \gtrsim_\alpha (W|I_N|)^{1/2}\asymp_\alpha N^{\alpha/4}.
\]
With $\widetilde g_N=g_N/\|g_N\|_{H^s}$, homogeneity gives
\[
 \|\widetilde g_N\|_{H^s}=1,\qquad
 \|\mathcal M\widetilde g_N\|_{L^{2,\infty}([-1,1])}
 \gtrsim_{\alpha,s} N^{\alpha/4-s}\longrightarrow\infty .
\]
\end{proof}

\phantomsection\label{proof:time-optimal}
To test the time factor in \eqref{eq:max}, take $g\in\Sch$ with
$0\ne\widehat g\in C_c^\infty((1,2))$ and normalize
$\|g\|_{\dot H^s}=1$, $s=\alpha/4$. Since
$e^{i|\xi|^\alpha/2}-1\ne0$ on $(1,2)$,
$c_g=\|U_{1/2}g-g\|_{\weak}>0$. For $T>0$ set
$R=T^{-1/\alpha}$ and $g_T(x)=R^{1/2-s}g(Rx)$. Then
\[
 \begin{aligned}
 \|g_T\|_{\dot H^s}&=1,\\
 \Big\|\sup_{0<|t|<T}|U_tg_T-g_T|\Big\|_{\weak}
 &\ge \|U_{T/2}g_T-g_T\|_{\weak}
 =R^{-s}c_g=T^{1/4}c_g .
 \end{aligned}
\]
Thus the uniform operator norm in \eqref{eq:max} is comparable to
$T^{1/4}$ for every $T>0$. This lower bound for the maximal norm does not settle the
pointwise rate $\gamma=1/4$ in Corollary~\ref{cor:rate}.

\end{document}